\documentclass[12pt,A4paper]{article}
\usepackage{graphicx} 

\usepackage{amsmath, amssymb, amsthm, amsfonts, dsfont}
\usepackage[margin=2.5cm]{geometry}
\usepackage{appendix}
\usepackage[capitalise]{cleveref}
\usepackage{xcolor}
\usepackage{bbm}

\newcommand{\E}{\mathbb{E}}
\renewcommand{\P}{\mathbb{P}}

\newcommand{\J}{\mathcal{J}}
\renewcommand{\epsilon}{\varepsilon}

\renewcommand{\subset}{\subseteq}

\newtheorem{theorem}{Theorem}[section]
\newtheorem{lemma}[theorem]{Lemma}
\newtheorem{corollary}[theorem]{Corollary}

\newtheorem{observation}[theorem]{Observation}
\newtheorem{definition}[theorem]{Definition}
\newtheorem{conjecture}[theorem]{Conjecture}

\crefname{conjecture}{Conjecture}{Conjectures}
\Crefname{conjecture}{Conjecture}{Conjectures}

\title{Packing Erd\H{o}s-Rogers graphs and a conjecture on Ramsey-minimal graphs}
\author{Lachlan Dunn\thanks{School of Mathematics and Statistics, University of New South Wales, Sydney, Australia. Email: {\tt lachlan.j.dunn@unsw.edu.au}} \and Anita Liebenau \thanks{School of Mathematics and Statistics, University of New South Wales, Sydney, Australia. Email: {\tt a.liebenau@unsw.edu.au}}}
\date{\today}

\begin{document}

\maketitle


\begin{abstract}
    A graph $G$ is called $q$-Ramsey-minimal for $K_s$ if every $q$-colouring of the edges of $G$ contains a monochromatic copy of $K_s$, but no proper subgraph of $G$ has this property. Let $s_q(K_s)$ denote the smallest minimum degree of a graph that is $q$-Ramsey-minimal for $K_s$. The study of this parameter was initiated by Burr, Erdős and Lovász in 1976, who showed that $s_2(K_s)=(s-1)^2$.

    In this paper, we show that, for every fixed $s\geq 3$,$$s_q(K_s)=\Theta(q^2\log q),$$ thereby settling a conjecture of Fox, Grinshpun, Person, Szabó and the second author. For $s=3$, we obtain explicit constants, showing that $$(1/4+o(1))q^2\log q\leq s_q(K_3)\leq (8/3+o(1))q^2\log q,$$ improving on previous work of Guo and Warnke.
    
    Our main technical contribution is a packing of $\Theta(\sqrt{n/\log n})$ Erd\H{o}s-Rogers graphs on a common vertex set of size $n$, that is, a collection of pairwise edge-disjoint $K_s$-free graphs such that each contains a copy of $K_{s-1}$ in every set of at least $C\sqrt{n\log n}$ vertices, for some constant $C=C(s)$.
\end{abstract}

\section{Introduction}
A graph~$G$ is called $q$-\textit{Ramsey} for a graph~$H$ if every $q$-colouring of the edges of~$G$ contains a monochromatic copy of~$H$. 
Famously, Ramsey's theorem~\cite{Ramsey} states that for every finite graph~$H$ and every~$q$ there exists a finite graph~$G$ which is $q$-{Ramsey} for~$H$. 
Interesting questions arise for graphs~$G$ that are minimal with respect to being $q$-Ramsey for a graph~$H$. 
Along these lines, we say that a graph~$G$ is $q$\textit{-Ramsey-minimal} for~$H$ if~$G $ is $q$-Ramsey for~$H$, but no proper subgraph $G'\subsetneq G$ has this property. Let $\mathcal{M}_q(H)$ denote the family of graphs $G$ that are $q$-Ramsey-minimal with respect to~$H$. 

Many classical Ramsey-type parameters correspond to extremal parameters of $\mathcal{M}_q(H)$. For example, $r_q(H)=\min_{G \in \mathcal{M}_q(H)}v(G)$ is the infamous $q$-Ramsey number of $H$, whereas the size-Ramsey number $\hat{r}_q(H)$ is given by $\min_{G \in \mathcal{M}_q(H)}e(G)$.  
Burr, Erd\H{o}s and Lov\'asz \cite{BurrErdosLovasz1976} initiated the systematic study of other graph parameters of $\mathcal{M}_2(K_s)$, where $K_s$ denotes the complete graph on $s$ vertices, including the chromatic number, the minimum and maximum degree, and the connectivity, which sparked many follow-up works in numerous directions
\cite{Bollobas, BURR1981227, BURR19851, Luczak_1994, Rodl}.

One of the parameters that has received increased attention in recent years is the smallest minimum  degree of Ramsey minimal graphs. For an integer $q$ and a graph $H$, let $s_q(H)$ denote the parameter defined by 
\[ s_q(H) = \min_{G \in \mathcal{M}_q(H)}\delta(G), \]
where $\delta(G)$ denotes the minimum degree of $G$, as usual. 
Burr, Erd\H{o}s and Lov\'asz~\cite{BurrErdosLovasz1976} determined that $s_2(K_{s})=(s-1)^2$, contrasting the exponential growth rate of the Ramsey number $r_2(K_s).$ 
In fact, the value of $s_2(H)$ is known exactly for other graphs~$H$, 
including complete bipartite graphs~\cite{FoxLin}, trees and cycles~\cite{madoc41425}, and complete graphs with a pendant edge~\cite{FOX2014120}. However, much less is known when the number of colours exceeds two, even in the case where~$H$ is the complete graph~$K_s$. 

For fixed $s$, Fox, Grinshpun, Liebenau, Person and Szab\'o~\cite{FoxGrinshpunLiebenauPersonSzabo2016} determined $s_q(K_{s})$ up to  polylogarithmic factors, by showing that there exist positive constants $c_s,C_s$ depending only on $s$ such that for all $q\ge 3$ and $s \geq 4$ we have
\begin{equation}\label{eq:srkk}
c_s q^2\frac{\log q}{\log\log q}
\leq s_q(K_{s})
\leq C_sq^2(\log q)^{8(s-1)^2}. 
\end{equation} 
They also found a connection between $s_q(K_{s})$ and the so-called {\em Erd\H{o}s-Rogers function}, denoted by $f_{s,s+1}(n)$, which is the size of the largest $K_s$-free set of vertices that can be found in every $K_{s+1}$-free graph on $n$ vertices. We provide more background on the Erd\H{o}s-Rogers function and details on the connection to $s_q(K_{s})$ in Section~\ref{sec:ER}. Let us mention here that $f_{s,s+1}(n)=\Theta(\sqrt{n\log n})$ has recently been proved in a breakthrough by Morris, Sahasrabudhe and Verstra\"ete~\cite{Morris2026}.
The authors of~\cite{FoxGrinshpunLiebenauPersonSzabo2016} found that, under some conditions on $f_{s-1,s}(n)$, a simple recursion gives the lower bound $s_q(K_{s})=\Omega(q\cdot (f_{s-1,s}(q))^2)$. 
They also conjectured that one should be able to pack graphs that are optimal for the Erd\H{o}s-Rogers function, which they showed would prove that the lower bound is tight up to the multiplicative constant. 
\begin{conjecture}[Conjecture 5.2 in~\cite{FoxGrinshpunLiebenauPersonSzabo2016}]\label[conjecture]{conj:aux}
    For every fixed $s \geq 3$,
    $s_q(K_{s})=\Theta(q\cdot (f_{s-1,s}(q))^2)$.
\end{conjecture}

Fox, Grinshpun, Liebenau, Person and Szab\'o also considered $s\to\infty$ and proved an upper bound on $s_q(K_{s})$ that is polynomial in both $s$ and $q$. This has been improved subsequently 
by H\'an, R\"odl and Szab\'o~\cite{HanRodlSzabo2018}, Bamberg, Bishnoi and Lesgourgues~\cite{BambergBishnoiLesgourgues2022}, Bishnoi and Lesgourgues~\cite{BishnoiLesgourgues2025}, and most recently by Attwa, Mattheus, Szab\'o and Verstra\"ete~\cite{AttwaMattheusSzaboVerstraete2025}. We refer to \cite{AttwaMattheusSzaboVerstraete2025} for a more detailed exposition on these results. 
For our range of interest, when  $s$ is fixed, the best known upper bound for general $s$ is due to Attwa, Mattheus, Szab\'o and Verstra\"ete~\cite{AttwaMattheusSzaboVerstraete2025}, who proved that for all $s \geq 3$, we have
\begin{equation}\label{eq:2}
    s_q(K_{s}) \leq C_s(q\log q)^2, 
\end{equation}
for some constant $C_s$ depending on $s$. In combination with the lower bound in~\eqref{eq:srkk}, this determines the dependence on $q$ up to a factor of $O(\log q \log \log q)$ for fixed $s \geq 4$.

Our first main result determines the order of magnitude of $s_q(K_{s})$ for fixed $s$ and $q$ tending to infinity. 
\begin{theorem}\label{thm:asymp}
    For every $s\geq 3$, there exists a constant $c_s>0$ such that for sufficiently large~$q$ we have 
    $$c_sq^2\log q \leq s_q(K_{s}) \leq 2^{88}s^6q^2 \log q,$$
    and hence
    $$s_q(K_{s})=\Theta_s(q^2\log q).$$
\end{theorem}
In particular, since $f_{s,s+1}(q)=\Theta(\sqrt{q\log q})$ has been established, this implies the following. 
\begin{corollary}
Conjecture~\ref{conj:aux} is true. 
\end{corollary}
We remark that the lower bound in \cref{thm:asymp} follows rather straightforwardly from the now-known order of magnitude of $f_{s,s+1}(n)$, together with the recursion from~\cite{FoxGrinshpunLiebenauPersonSzabo2016} mentioned above. For the upper bound, we construct a novel packing
of $K_{s+1}$-free graphs on $n$ vertices in which every set of size $C\sqrt{n\log n}$ contains a copy of $K_s$, for some constant $C$. These are slight alterations of copies of the random graph that was constructed in~\cite{Morris2026}.  
We elaborate on the details in \Cref{sec:ER}.

We also address the special case where $K_{s}$ is a triangle. 
In 2016, it was proved by Fox, Grinshpun, Liebenau, Person and Szab\'o~\cite{FoxGrinshpunLiebenauPersonSzabo2016} that, for all $q \geq 2$, we have 
$
c q^2\log q\leq s_q(K_3)\leq C (q\log q)^2,
$
for some constants $c,C>0$. More recently, Guo and Warnke~\cite{Guo2020} showed that $s_q(K_3)=\Theta(q^2\log q)$.
However, no bounds on the leading constant were previously known. 
For our second main result, we prove the following upper and lower bounds on $s_q(K_3)$, which determine $s_q(K_3)$ up to a factor of $32/3+o(1)$.
\begin{theorem}\label{thm:s_q}
    As $q \to \infty$, we have
    $$\left (\frac{1}{4}+o(1) \right )q^2\log q \leq s_q(K_3) \leq \left (\frac{8}{3}+o(1) \right )q^2\log q.$$
\end{theorem}

The proof for these bounds uses similar ideas as the proof for \Cref{thm:asymp}, but the arguments are more delicate since our focus is on optimising the leading constant. For the lower bound, we optimise the recursion found in~\cite{FoxGrinshpunLiebenauPersonSzabo2016}. For the upper bound, we pack graphs that were first constructed by Hefty, Horn, King and Pfender~\cite{Hefty2026} for their recent breakthrough improvement on the asymmetric Ramsey numbers $R(3,k)$, where $R(3,k)$ denotes the smallest $n \in \mathbb{N}$ such that every triangle-free graph on $n$ vertices contains an independent set of size $k$. 

We next provide more details on the connection to the Erd\H{o}s-Rogers function, and give a sketch of the proofs. 

\subsection{The Erd\H{o}s-Rogers function}\label{sec:ER}

Let us first introduce some necessary notation. We call a graph $G$ {\em $H$-free} if $G$ does not contain $H$ as a subgraph. The {\em $s$-independence number of $G$}, denoted by $\alpha_s(G)$, is the largest cardinality of a subset $I \subseteq V(G)$ such that $G[I]$ is $K_s$-free. 
We note that, with this notation, the Erd\H{o}s-Rogers function $f_{s,s+1}(n)$ may be written as 
$$f_{s,s+1}(n) = \min\{\alpha_s(G):G \text{ is a } K_{s+1}\text{-free graph on $n$ vertices}\}.$$

Before describing the connection to our parameter of interest, $s_q(K_{s+1})$\footnote{We note that we shift from $s_q(K_{s})$ to $s_q(K_{s+1})$ for ease of notation in our proofs.}, let us mention recent exciting developments on $f_{s,s+1}(n)$. 

For $s=2$, the Erd\H{o}s-Rogers function is often described as an inverse to the classical off-diagonal Ramsey number $R(3,k)$, since $f_{2,3}(n)< k$ if and only if there is an $n$-vertex triangle-free graph with independence number less than $k$, which is if and only if $n < R(3,k)$.  
The recursive upper bound on Ramsey numbers by Erd\H{o}s and Szekeres~\cite{ESz35} implies that $R(3,k)=O(k^2)$, while Erd\H{o}s~\cite{Erdos1957} proved the first non-trivial lower bound on $R(3,k)$ in 1957. Since then, the upper bound has been improved multiple times~\cite{AJTAI19811,GRIGGS1983145, SHEARER198383}, with the best known bound due to Shearer~\cite{SHEARER1991300} from 1991. 
The lower bound has seen a much more vivid trajectory recently~\cite{Boh,BK, Campos2025AR3k,article,Kim1995,Krivelevich1995,Spencer1977}, 
culminating 
in the best known lower bound by Hefty, Horn, King and Pfender~\cite{Hefty2026}.
For a much more detailed exposition of the luminous history of $R(3,k)$, we refer the reader to the excellent survey by Morris~\cite{Morris}. 
Summarising the bounds of~\cite{Hefty2026} and~\cite{SHEARER1991300}, we have
$$\left(\frac{1}{2}+o(1) \right)\frac{k^2}{\log k} \leq R(3,k) \leq (1+o(1))\frac{k^2}{\log k}.$$
Equivalently, in terms of the Erd\H{o}s-Rogers function $f_{2,3}(n)$, we have 
\begin{equation}\label{eq:ERtriangle}
    \left(\frac{1}{\sqrt{2}}+o(1)\right)\sqrt{n \log n}\leq f_{2,3}(n) \leq (1+o(1))\sqrt{n \log n}.
\end{equation}

Now we shift our focus to general $s$. The lower bound was first considered by Bollob\'as and Hind \cite{BOLLOBAS1991119} in 1991, who showed that $f_{s,s+1}(n) =\Omega(\sqrt{n})$. Following this, a consequence of a theorem of Shearer \cite{Shearer1995} improved the bound to $\Omega(\sqrt{n \log n /\log \log n})$. Then, as noted by Huy Pham (see \cite{Morris2026}), it follows from a result of Joret, Micek, Reed and
Smid \cite{Joret_Micek_Reed_Smid_2021} that $f_{s,s+1}(n) =\Omega(\sqrt{n \log n})$. In terms of the upper bound, Erd\H{o}s and Rogers~\cite{Erdös_Rogers_1962} were the first to obtain a non-trivial upper bound when they showed that $f_{s,s+1}(n)=O(n^{1-\epsilon(s)})$ for some constant $\epsilon(s)$ depending on $s$. Subsequently, this result was improved in the case $s=3$ by Bollob\'as and Hind \cite{BOLLOBAS1991119} and Krivelevich~\cite{Krivelevich_1994, Krivelevich1995}. For general $s$, the first breakthrough was by Dudek and R\"odl \cite{DudekRodl2011}, who showed that $f_{s,s+1}(n)=O(n^{2/3})$. Their work was then developed further \cite{DudekRetterRodl2014, MubayiVerstraete2025,Wolfovitz2013}, culminating in a key paper by Morris, Sahasrabudhe, and Verstra\"ete \cite{Morris2026} that closed the gap between the upper and lower bounds, establishing that we have 
\begin{equation}\label{eq:ER}
    f_{s,s+1}(n) =\Theta(\sqrt{n \log n}).
\end{equation}

We now explain the connection between the Erd\H{o}s-Rogers function and $s_q(K_{s+1})$, as well as the motivation behind \cref{conj:aux}, in more detail. As mentioned above, Fox, Grinshpun, Liebenau, Person and Szab\'o~\cite{FoxGrinshpunLiebenauPersonSzabo2016} showed that we have $s_q(K_{s+1})=\Omega(q\cdot (f_{s,s+1}(q))^2),$ provided that $f_{s,s+1}(q)/\sqrt{q}$ is a sufficiently large polylogarithmic function. We note that the latter condition has been established now that we know that  $ f_{s,s+1}(q) =\Omega(\sqrt{q \log q}).$ 
For the upper bound on $s_q(K_{s+1})$, the authors of~\cite{FoxGrinshpunLiebenauPersonSzabo2016} proved  the following theorem. It relies on powerful tools called signal senders developed by Burr, Erd\H{o}s and Lov\'asz~\cite{BurrErdosLovasz1976} for $q=2$, and by Burr, Ne\v{s}et\v{r}il and R\"odl~\cite{BURR19851} for larger $q$. 
\begin{theorem}[\cite{FoxGrinshpunLiebenauPersonSzabo2016}]\label{thm:colourpattern}
    Let $G_1,\ldots,G_q$ be a collection of $q$ edge-disjoint graphs on a common vertex set of size $n$. For every $i \in [q]$, suppose that $G_i$ is $K_{s+1}$-free and $\alpha_s(G_i)<n/q$. Then $s_q(K_{s+1}) \leq n$.
\end{theorem}
We note that if such a collection $G_1,\ldots,G_q$ exists on $n$ vertices, 
then each $G_i$ is a witness for $f_{s,s+1}(n) < n/q.$ Moreover, it is not hard to deduce from \cref{thm:colourpattern} that 
if we can construct a collection of edge-disjoint $K_{s+1}$-free graphs $G_1,\ldots,G_q$ on $n$ vertices, each satisfying $\alpha_s(G_i)\le C f_{s,s+1}(n)$, for some absolute constant $C>0$, then indeed $s_q(K_{s+1})= O(q\cdot (f_{s,s+1}(q))^2).$ Thus, Conjecture~\ref{conj:aux} is asking in disguise whether graphs witnessing strong upper bounds on the Erd\H{o}s-Rogers function can be packed efficiently on the same vertex set.
 We are able to answer this question positively by explicitly constructing such a packing.
\begin{theorem}\label{thm:packing2}
    Fix $s \geq 2$. There exists an $n_0$ such that the following holds for all $n \geq n_0$. For $q = \lfloor 2^{-4}s^{-3}\sqrt{n/\log n}\rfloor$, there exists a collection $G_1,\ldots,G_q$ of pairwise edge-disjoint $K_{s+1}$-free graphs on a common vertex set of size $n$ such that $\alpha_s(G_i) \leq 2^{42}s^3\sqrt{n \log n}$ for $i \in [q]$.
\end{theorem}
Together with \cref{thm:colourpattern}, this immediately implies the upper bound in \cref{thm:asymp} by considering the first $q':= \lfloor 2^{-42}s^{-3}\sqrt{n/\log n}\rfloor$ graphs $G_1,\ldots,G_{q'}$.

\medskip
\noindent
{\bf Proof sketch.}
In the proof of Theorem~\ref{thm:packing2}, we will use the graph construction of Morris, Sahasrabudhe and Verstra\"ete \cite{Morris2026} used to prove the currently best upper bound on $f_{s,s+1}(n)$. For those unfamiliar, we begin with a rough sketch of their construction. They begin by constructing two independent copies of a random graph on separate vertex sets of size~$n^{7/8}$. They then blow each copy up by a factor of~$n^{1/8}$ (that is, replace each vertex by an independent set of size~$n^{1/8}$ and replace each edge by a complete bipartite graph), and randomly map the resultant graphs onto a common vertex set of size~$n$. They then delete any multi-edges, and also delete edges to destroy any copies of~$K_{s+1}$. Consequently, they obtain a $K_{s+1}$-free graph (called~$G$), which they then show has sufficiently small $s$-independence number. 

For our packing construction, we sample $q=\Theta(\sqrt{n/\log n})$ independent copies of $G$ on a common vertex set of size $n$. To ensure that these copies are edge-disjoint, we delete any edge that appears in two (or more) colours. As a result, we obtain $q$ graphs on a common vertex set, which are individually $K_{s+1}$-free and pairwise edge-disjoint. The remainder of our proof shows that the additional edge deletions do not inflate the individual $s$-independence number of each graph by too much. Specifically, we show that the edge density of each colour is sufficiently small so that with high probability we only delete a small though constant proportion of the edges of each subgraph. As it turns out, the upper bound on $\alpha_s(G_i)$ in \cite{Morris2026} contains a sufficient amount of slack to handle the added edge deletions, and as such we obtain the same bound for each $\alpha_s(G_i)$ following the additional edge deletions. 

\medskip

For the triangle case when $s=2$, we construct the following alternative packing. We stress that both the graphs being packed, and the packing technique differ from those of Theorem~\ref{thm:packing2}, in the effort of optimising constants.
\begin{theorem}\label{thm:packing}
    For any $\epsilon>0$ there exists an $n_0$ such that the following holds for all $n \geq n_0$. There exists a collection $G_1,\ldots,G_q$ of $q=\lfloor \sqrt{3}/2\cdot \sqrt{n/\log n}\rfloor$ edge-disjoint triangle-free graphs on a common vertex set of size $n$ such that $\alpha(G_i)\leq 2\cdot 3^{-1/2} \cdot (1+\epsilon)\sqrt{n \log n}$ for $i\in [q]$.
\end{theorem} Similarly to the above, this implies the upper bound in \cref{thm:s_q} by considering the first $q'= \lfloor (\sqrt{3}/2 -\delta)\sqrt{n /\log n}\rfloor$ graphs $G_1$,...,$G_{q'}$ and applying  \cref{thm:colourpattern}, where $\delta>0$ is a suitable constant that tends to 0 as $\epsilon\to 0$.

\medskip

\noindent
{\bf Proof sketch.}
Here, we have 
$$f_{2,3}(n) \geq k \quad \iff \quad n \geq R(3,k),$$
and as such we will use the construction of Hefty, Horn, King and Pfender \cite{Hefty2026} that proves the currently best lower bound on $R(3,k)$. As a brief overview, their approach first constructs two independent Erd\H{o}s-Renyi random graphs (called $G_R$ and $G_B$), blows each up by an appropriate factor, and randomly maps the blow-ups onto the same vertex set of size $n$. They then delete edges to destroy any triangles. Consequently, they obtain a triangle-free graph, which they then show has independence number of size $(1+o(1))\sqrt{n \log n}$.

For our purposes, we will construct $q$ pairwise edge-disjoint copies of $G_R$ and $G_B$ (by multiplying the edge density of each by a factor of $q$, and randomly colouring each edge with one of $q$ colours), and then perform the blow-up, random mapping and edge deletions as before. Consequently, each colour will be distributed identically to the construction in \cite{Hefty2026}, and each edge will overlap with at most one edge of a different colour. For each such conflict, we will randomly delete one of the two conflicting edges. This will result in a sequence of $q$ edge-disjoint triangle-free graphs. The remainder of our proof deals with bounding the increased independence number that results from our additional edge deletions. By optimising the edge density of the graphs $G_R$ and $G_B$, we obtain an independence number for each graph of size $(2/\sqrt{3}+o(1))\sqrt{n\log n}$.

\subsection{Paper overview}
We begin in Section~\ref{sec:lems} with the proofs of the lower bounds of Theorems~\ref{thm:asymp} and \ref{thm:s_q}. Then, we will prove Theorems~\ref{thm:packing2} and \ref{thm:packing} in Sections~\ref{sec:ge3} and \ref{sec:2}, respectively. While the two constructions use similar ideas (specifically the recent idea of combining two random blow-ups of a graph, originating in \cite{Hefty2026}), the implementations of each are distinct. Additionally, in our proof of Theorem~\ref{thm:asymp} we make no attempt to optimise the leading constant, and sacrifice precision for readability. This contrasts with our proof of Theorem~\ref{thm:s_q}, where we must use extra care to obtain a better explicit leading constant. Consequently, each of the two sections has a slightly different methodology, and can be read separately.

We remark here that we drop floor and ceiling signs from now on whenever they are inconsequential.

\section{The lower bounds of Theorems~\ref{thm:asymp} and \ref{thm:s_q}}\label{sec:lems}

By a slight optimisation of a recursive lower bound of Fox, Grinshpun, Liebenau, Person and Szab\'o \cite[Section 3]{FoxGrinshpunLiebenauPersonSzabo2016}, we obtain the following result.
\begin{lemma}\label{lem:explicitlower}
    Fix $s \geq 2$ and let $c_s>0$ be a constant depending on $s$. If $f_{s,s+1}(q) \geq c_s\sqrt{q \log q}$ for sufficiently large $q$, then $$s_q(K_{s+1}) \geq \left(\frac{c_s^2}{2}+o(1) \right)q^2\log q.$$
\end{lemma}
Before beginning the proof, we require the following definitions. A collection $G_1,\ldots,G_q$ of $q$ edge-disjoint graphs on a common vertex set $V$ is called a \emph{colour pattern} on $V$. A colour pattern is called $K_{s+1}$\emph{-free} if $G_i$ is $K_{s+1}$-free for $i \in [q]$. Given a colouring $\chi:V \to [q]$ of the vertex set, a copy of $K_{s}$ in $G_i$ is strongly monochromatic if each of its vertices is coloured $i$ under $\chi$. The \emph{$q$-colour $s$-clique packing number} $P_q(s)$ is the smallest integer $n$ such that there exists a $K_{s+1}$-free colour pattern $G_1,\ldots,G_q$ on a vertex set $V$ of size $n$ such that any $q$-colouring of $V$ contains a strongly monochromatic $K_s$. The next result is given by Fox, Grinshpun, Liebenau, Person and Szab\'o \cite[Theorem 1.5]{FoxGrinshpunLiebenauPersonSzabo2016}, following an argument of Burr, Erd\H{o}s and Lov\'asz \cite{BurrErdosLovasz1976}.
\begin{lemma}\label{lem:col}
    For all integers $s,q \geq 2$, we have $s_q(K_{s+1})=P_q(s)$.
\end{lemma}
Hence it suffices to consider $P_q(s)$ to prove statements about $s_q(K_{s+1})$. With this in mind, we now prove Lemma~\ref{lem:explicitlower}.
\begin{proof}[Proof of Lemma~\ref{lem:explicitlower}]
    Fix $s \geq 2$. Let $V$ be a vertex set of size $n$. Let $g(n)$ denote the minimum value of $q$, such that for any $K_{s+1}$-free colour pattern $G_1,\ldots,G_q$ on the vertex set $V$, we can construct a colouring of $V$ with $q$ colours without a strongly monochromatic $K_s$. Thus, we have $P_{g(n)}(s)>n$.

    Now, let $G_1,\ldots,G_{g(n-c_s\sqrt{n \log n})+1}$ be a $K_{s+1}$-free colour pattern on the vertex set $V$. As $f_{s,s+1}(n) \geq c_s\sqrt{n \log n}$, there exists an $S \subset V$ such that $|S| \geq c_s\sqrt{n \log n}$ and such that $S$ is $K_s$-free in $G_{g(n-c_s\sqrt{n \log n})+1}$. We colour $S$ with the colour $g(n-c_s\sqrt{n \log n})+1$. Next, we note that we can construct a colouring of $V \setminus S$ with $g(n-c_s\sqrt{n \log n})$ colours without a strongly monochromatic $K_s$ (for the colour pattern $G_1,\ldots,G_{g(n-c_s\sqrt{n \log n})})$. By combining the colourings of $V \setminus S$ and $S$, we would obtain a colouring of $V$ with $g(n-c_s\sqrt{n \log n}) +1$ colours and without a strongly monochromatic $K_s$. Hence, we must have $g(n) \leq g(n-c_s\sqrt{n \log n}) +1$. By solving this recurrence with initial condition $g(1)=1$, we have that $$g(n)\leq\left(\frac{2}{c_s} +o(1)\right)\sqrt{\frac{n}{\log n}}.$$
    
    Now, fix $\epsilon>0$ and set $n = (1-\epsilon) \left(c_s^2/2\right)q^2 \log q$. Hence, we have $$q=(1-\epsilon)^{-1/2}\left(\sqrt{2}/c_s\right) \sqrt{n / \log q},$$ and $\log q=(1/2+o(1))\log n$, so that 
    $$q=(1-\epsilon)^{-1/2}\left(2/c_s+o(1)\right) \sqrt{n / \log n}>g(n).$$
    As $g(n)$ and $P_q(s)$ are non-decreasing, by Lemma~\ref{lem:col} it follows for sufficiently large $q$ that $s_q(K_{s+1})=P_q(s)\geq P_{g(n)}(s)>n=(1-\epsilon) \left(c_s^2/2\right)q^2 \log q$. Hence taking $\epsilon \to 0$ proves the result.
\end{proof}

\begin{proof}[Proof of lower bounds in Theorems~\ref{thm:asymp} and~\ref{thm:s_q}.]
    To obtain the lower bound in \Cref{thm:asymp}, we apply \Cref{lem:explicitlower} with the lower bound (\ref{eq:ER}). Similarly, we apply \Cref{lem:explicitlower} with the lower bound (\ref{eq:ERtriangle}) to obtain the lower bound in \Cref{thm:s_q}.
\end{proof}

\section{Proof of \cref{thm:packing2}}\label{sec:ge3}



We are modifying the construction from~\cite{Morris2026}. To ease comparison,  we retain their structure and notation when possible. 

\subsection{The construction of $G_1,\ldots,G_q$}\label{sec:construction2}

To begin, we require the following random graph construction.
\begin{definition}
    For a graph $J$ and non-negative integers $n$ and $m$, the random graph $R=R(n,m,J)$ has vertex set $[n]$ and edge set 
    $$E(R)=E(J_1)\cup \cdots \cup E(J_m),$$
    where each $J_i$ is chosen independently and uniformly at random from all copies of $J$ in $K_n$.
\end{definition}
We define the following parameters identically to \cite{Morris2026} (with the addition of $q$). For the sake of readability, we omit floors and ceilings when they are inconsequential. Let
\begin{equation}\label{eq:params}
    \ell = \frac{1}{2^{37}s}\sqrt{\frac{n}{\log n}}, \quad m=2^{44}s^3\sqrt{n}\log^{3/2}n, \quad r=n^{1/8}, \quad k=2^{40}s^3\sqrt{n\log n}, \quad  q=\gamma\sqrt{\frac{n}{\log n}},
\end{equation}
with $\gamma =2^{-4}s^{-3}$. Let $J$ denote the Tur\'an graph $T_s(\ell/r)$, which is the balanced complete $s$-partite graph on $\ell/r$ vertices. We define two sets $$V_A=\{u_1,\ldots,u_{n/r}\} \quad \text{ and }\quad V_B=\{w_1,\ldots,w_{n/r}\}, $$ 
and let 
$$U_1\  \dot\cup\  \ldots\ \dot\cup\  U_{n/r} = [n] \quad \text{ and } \quad W_1\ \dot\cup\ \ldots\ \dot\cup\  W_{n/r} = [n]$$ 
be two uniform random equitable partitions of $[n]$. 
These will be the $r$-sets corresponding to the blow-ups of 
$u_1,\ldots,u_{n/r}$ and $w_1,\ldots,w_{n/r}$ in the graphs that we define next.

We now perform the following construction for each $i\in [q]$. Let $A_i$ be a copy of $R(n/r,m,J)$ on $V_A$, and let $B_i$ be a copy of $R(n/r,m,J)$ on $V_B$, with all $2q$ random choices being mutually independent. Let 
$$\J_{A_i}=\{J_1^{A_i},\ldots,J_m^{A_i}\} \quad \text{ and }\quad \J_{B_i}=\{J_1^{B_i},\ldots,J_m^{B_i}\}$$
denote the collection of copies of $J$ in $A_i$ and $B_i$ respectively. Let $A_i^*$ and $B_i^*$ denote the blow-ups of $A_i$ and $B_i$, respectively, on vertex set $[n]$, such that the sets $U_i$ and $W_j$ correspond to vertices $u_i\in V_A$ and $w_j\in V_B$, for all $i,j\in [n/r]$. That is, a pair $xy\in\binom{[n]}{2}$ is an edge of $A_i^*$ if, say, $x\in U_{j_1}$, $y\in U_{j_2}$, and $u_{j_1}u_{j_2}$ is an edge in $A_i$; and similarly for $B_i^*$. 
Now define $G_i^*$ on vertex set $[n]$ as the union of $A_i^*$ and $B_i^*$. 

The graphs $G_1^*,\ldots,G_q^*$ may contain copies of $K_{s+1}$, and they may also share edges. To define the necessary edge deletions, we introduce a final piece of notation. For $j \in [m]$, let $J_j^{A_i*}$ and $J_j^{B_i*}$ denote the blow-ups of $J_j^{A_i}$ and $J_j^{B_i}$ in $G_i^*$, respectively, and set 
$$\mathcal{J}_{A_i}^*=\{J_j^{A_i*}:J_j^{A_i} \in \mathcal{J}_{A_i}\}, \quad \mathcal{J}_{B_i}^*=\{J_j^{B_i*}:J_j^{B_i} \in \mathcal{J}_{B_i}\}, \quad \text{ and }\quad  \mathcal{J}^*_i:=\mathcal{J}_{A_i}^* \cup \mathcal{J}_{B_i}^*.$$ 
We now perform the following deletion steps to $G_i^*$. 
\begin{enumerate}
    \item (Deletion step 1) Define $$D_1^i:=\{xy \in E(G^*_i): \{x,y\} \subset V(J) \cap V(J') \text{ for some }J,J' \in \mathcal{J}^*_i \text{ with }J \neq J'\},$$ and let $\widetilde{G}_i$ be the graph with vertex set $[n]$ and edge set $E(G^*_i) \setminus D_1^i$.
    \item (Deletion step 2) Let $\mathcal{T}_i$ be the collection of triangles $T \subset \widetilde{G}_i$ such that $V(T) \not \subseteq V(J)$ for every $J \in \mathcal{J}^*_i$. For each $T \in \mathcal{T}_i$, choose an edge using the following procedure. If $T$ has exactly one edge from $A_i^*$ or exactly one edge from $B_i^*$, then choose that edge. Otherwise, choose any edge. Then, let $D_2^i$ be the collection of chosen edges, and let $\widehat{G}_i$ be the graph with vertex set $[n]$ and edge set $E(\widetilde{G}_i) \setminus D_2^i$.
    \item (Deletion step 3) Define 
    $$D_3^i:=\{xy \in E(\widehat{G}_i): xy\in E(\widehat{G}_j) \text{ for some }j \neq i\},$$
    and let $G_i$ be the graph with vertex set $[n]$ and edge set $E(\widehat{G}_i) \setminus D_3^i$.
\end{enumerate}
Now, define $G'$ on vertex set $[n]$ as the union of $G_i^*$ for $i \in [q]$, and define $A'$ on vertex set $V_A$ as the union of $A_i$ for $i \in [q]$, and similarly for $B'$.
We begin by noting that the graphs $G_i$ are edge-disjoint by deletion step 3, and that by deletion step 1 each edge is in a unique copy of $J$ (in its corresponding colour).
\begin{observation}
    For every $i \in [q]$ and every edge $xy \in E(G_i)$, there is a unique $J^* \in \mathcal{J}_i^*$ with $x,y \in V(J^*)$. Additionally, $xy \notin E(G_j)$ for any $j \neq i$.
\end{observation}
We also note that $\widehat{G}_i$ is constructed identically to the graph $G$ constructed in \cite{Morris2026}, and that $G_i \subseteq \widehat{G}_i$, and hence it follows from \cite[Lemma 2.3]{Morris2026} that $G_i$ is $K_{s+1}$-free.
\begin{observation}
    For all $i \in [q]$, $G_i$ is $K_{s+1}$-free.
\end{observation}
As a result of these two observations, to prove \Cref{thm:packing2} it remains to show for every $i \in [q]$ that every set of vertices of $G_i$ of size $4k$ contains a copy of $K_s$ with high probability. To this end, we define the \textit{projection} of a set $S \subset [n]$ onto $V_A$ to be
$$\pi_{A}(S)=\{u_j \in V_A:U_j \cap S \neq \emptyset\},$$
and define the projection $\pi_{B}(S)$ analogously. 

To prove \Cref{thm:packing2}, we will first show (with high probability) that every set of vertices in $G_i$ of size $4k$ contains a projection of size at least $k$ to either $V_A$ or $V_B$. As a result, we can choose a subset $S \subset V(G_i)$ of size $k$ with, say, $|\pi_{A}(S)|=k$. Then, we will show that with high probability each such $S$ does not contain too many edges deleted in steps 1,2 or 3. This will imply that with high probability $S$ contains a copy of $K_s$, completing the proof. 

We begin by noting that each set of vertices has a sufficiently large projection, which follows verbatim from the proof of Observation 3.2 in \cite{Morris2026}.
\begin{observation}\label{obs:proj}
    With high probability, we have 
    $$\max\{|\pi_{A}(S)|, |\pi_{B}(S)|\} \geq k$$
    for every set $S \subset V(G_i)$ with $|S| \geq 4k$.
\end{observation}

\subsection{Bounding the number of deleted edges}\label{subsec:deleted}
In this subsection, we bound the number of edges deleted in each deletion step. For deletion steps 1 and 2, we show that we achieve an identical bound to \cite{Morris2026} with high probability in all colours. This is achieved by inserting the required union bound over all colours into their proofs, and showing that the conclusion of each proof still holds. For deletion step 3, we show that the edge density of each $G_i$ is sufficiently small with high probability. As a result, only a small proportion of edges are deleted in this step.

We require the following definitions. Given a graph $H$ and a set of vertices $S \subset V(H)$,
we define the set of \textit{closed pairs} in $S$ with respect to the graph $H$ to be 
$$X_H(S)=E(H[S]) \cup E(H^2[S]),$$
where $H^2$ is the graph on vertex set $V(H)$, with two vertices adjacent if their distance in $H$ is at most two. That is, a pair $xy\in \binom{S}{2}$ is included in $X_H(S)$ if $xy$ is an edge in $H$, or if there is a path of length two in $H$ between $x$ and $y$. We have the following observation \cite[Observation 3.3]{Morris2026}.

\begin{observation}
    Suppose that the edge $e \in E(A_i^*)$ is removed in one of the first two deletion steps, and choose $J^* \in \mathcal{J}_{A_i}^*$ with $e \in E(J^*)$. Then $e$ must either be closed with respect to $B_i^*$, or closed with respect to the union of the graphs in $\mathcal{J}_{A_i}^*\setminus \{J^*\}$.
\end{observation}
In deletion step 3, an edge $e \in \widehat{G}_i$ is deleted if it is also an edge of $\widehat{G}_j$ for some $j \neq i$. As a result, we define the set of \textit{collision-closed pairs} in $S$ with respect to the graph $H$ to be the edges of $H[S]$. The following observation follows immediately.
\begin{observation}
    Suppose that the edge $e \in E(A_i^*)$ is removed in the third deletion step. Then $e$ is collision-closed with respect to the union of the graphs in $\bigcup_{j \in [q] \setminus\{i\}}\mathcal{J}_{A_j}^*\cup \mathcal{J}_{B_j}^*$.
\end{observation}
Consequently, to bound the number of deleted edges, it suffices to bound the number of closed and collision-closed pairs. We will bound the number of closed pairs in Section~\ref{subsubsec:12} and the number of collision-closed pairs in Section~\ref{subsubsec:3}.



\subsubsection{Deletion steps 1 and 2}\label{subsubsec:12}
Let $\mathcal{A}_i$ denote the $\ell/r$-uniform hypergraph with vertex set $V(A_i)$ and edge set $\{V(J):J \in \mathcal{J}_{A_i}\}$. Additionally, let $H_i$ be the graph with vertex set $[m]$ and edge set $E(H_i)=\{j_1j_2:V(J_{j_1}^{A_i}) \cap V(J_{j_2}^{A_i}) \neq \emptyset\}$. Given a graph $H$ and sets $Y,Z \subset V(H)$, we write $e_H(Y,Z)$ for the number of edges in $H$ with one vertex in $Y$ and the other vertex in $Z$. Let $C=2^{10}$and $c=2^{-6}$.


We require the following lemmas from \cite{Morris2026}. We will say that an event holds with \textit{very high probability} if it fails with probability at most $n^{-1}$. In our case, we require the following events to hold with sufficiently large probability to allow a union bound across all colours.
\begin{lemma}\label{lem:closededges}
    Let $k/2r \leq t=O(s^3k/r)$. With very high probability, the following events hold for all $i \in [q]$.
    \begin{enumerate}
        \item $\mathcal{A}_i$ has maximum degree at most $Cs^2\log n$.
        \item $|\{v \in V(A_i):d_{\mathcal{H}}(v) \geq 8\}| \leq e(\mathcal{H})$ for every $\mathcal{H} \subset \mathcal{A}_i$ with $e(\mathcal{H}) \leq n^{1/4}$.
        \item $e_{H_i}(Y,Z) \leq n^{-c}|Y||Z|+C^2s^2(|Y|+|Z|)\log n$ for all sets $Y,Z\subset V(H_i)$ with $|Y|+|Z|=O(s^2t \log n)$.
        \item $e_{H_i}(Y,Z) \leq C|Z|$ for all sets $Y,Z\subset V(H_i)$ with $|Y|\leq n^c$ and $s^4|Y|\log^3n \leq |Z| \leq O(s^2t\log n)$.
        \item $\sum_{J \in \mathcal{J}_{A_i}}|V(J) \cap T| \cdot \mathbbm{1}[|V(J) \cap T| \geq C] \leq Ct$ for every set $T \subset V(A_i)$ with $|T|=t$.
    \end{enumerate}
\end{lemma}
\begin{proof}
    For point 1, let $d_{\mathcal{A}_i}(u)=|\{J \in \mathcal{J}_{A_i}: u \in V(J)\}|$ be the degree of a vertex in $\mathcal{A}_i$. By the proof of Lemma 5.2 of \cite{Morris2026}, we have $\P(d_{\mathcal{A}_i}(u) \geq Cs^2 \log n) \leq \frac{1}{n^2q},$ and hence taking a union bound over $[q]$ and vertices in $V(\mathcal{A}_i)$ obtains the result.

    We now prove point 2. By the proof of Lemma 5.3 of \cite{Morris2026}, the probability that there exists $\mathcal{H} \subset \mathcal{A}_i$ with $d \geq e(\mathcal{H})$ vertices of degree at least 8 and at most $n^{1/4}$ edges is at most $n^{-d/2}$. By noting that $d \geq e(\mathcal{H}) \geq 8$, and taking a union bound over the choices of $d$, $e(\mathcal{H})$ and $[q]$, the result follows.

    For point 3, let $\{v_1,\ldots,v_d\}=\{v \in V(J_y^{A_i}) \cap V(J_z^{A_i}):y \in Y, z \in Z, y \neq z\}$. For each $j \in [d]$, define
        $$|\{ y \in Y: v_j \in V(J_y^{A_i})\}|=a_j \quad \text{and}\quad |\{ z \in Z: v_j \in V(J_z^{A_i})\}|=b_j,$$
        and suppose without loss of generality that $\sum_ja_j \leq \sum_jb_j$. Firstly, note that if $d \leq C$, 
        \begin{equation}\label{eq:point3}
            e_{H_i}(Y,Z)\leq \sum_{j=1}^da_jb_j \leq \Delta(\mathcal{A}_i)\sum_{j=1}^da_j \leq \Delta(\mathcal{A}_i)\cdot d \cdot |Y| \leq C^2s^2|Y|\log n,
        \end{equation}
        where the final inequality follows by point 1. Now suppose $d > C$. By the proof of Lemma 5.4 of \cite{Morris2026}, for a given choice of $(|Y|,|Z|,d,(a_j), (b_j))$, the expected number of pairs $(Y,Z)$ such that the claim fails to hold is at most $n^{-cd}$. Hence, by union bounding over the choices of $(|Y|,|Z|,d,(a_j), (b_j))$ and $[q]$, the expected number of pairs $(Y,Z)$ such that the claim fails to hold is at most
        $$q\sum_{d=C}^{n/r}O\left(t^2\log^2n \cdot (Cs^2\log n)^{2d} \cdot n^{-cd}\right)=o(n^{-1}).$$

    For point 4, we first note that if $d \leq C$, we have
        $$e_{H_i}(Y,Z)\leq C^2s^2|Y|\log n \leq \frac{C^2|Z|}{s^2\log^2n},$$
        where the first inequality follows from (\ref{eq:point3}) and the second inequality follows from the assumptions of point 4.   Now suppose $d > C$. By the proof of Lemma 5.5 of \cite{Morris2026}, for a given choice of $(|Y|,|Z|,d,(a_j), (b_j))$, the expected number of pairs $(Y,Z)$ such that the claim fails to hold is at most $n^{-cd}$. Hence, by union bounding over the choices of $(|Y|,|Z|,d,(a_j), (b_j))$ and $[q]$, the expected number of pairs $(Y,Z)$ such that the claim fails to hold is at most
        $$q\sum_{d=C}^{n/r}O(n^ct\log n \cdot \log^{2d}n \cdot n^{-cd})=o(n^{-1}).$$

    For point 5, by the proof of Lemma 5.6 of \cite{Morris2026}, the probability that the lemma fails for a given $i$ is at most $n^{-t}$. Applying a union bound over $[q]$ gives the result.
\end{proof}

By applying the previous lemma, we obtain the following bound on the closed pairs in~$A_i$.
\begin{lemma}\label{lem:closedinA}
    Let $k/2r \leq t=O(s^3k/r)$. With very high probability, we have
    $$|X_{A_i}(T)|\leq 2^{-10}s^{-2}\binom{t}{2}$$
    for all $i \in [q]$ and every set $T \subset V(A_i)$ with $|T|=t$.
\end{lemma}
\begin{proof}
    By repeating the proof of Lemma 5.1 of \cite{Morris2026}, we see that the claim holds deterministically conditioning on points 1-5 in Lemma~\ref{lem:closededges}.
\end{proof}
We now transfer this bound to the closed pairs in $A_i^*$.
\begin{lemma}\label{lem:beta}
    With high probability, we have $$|X_{A_i^*}(S) \cup X_{B_i^*}(S)| \leq 2^{-7}s^{-2} k^2$$
    for all $i \in [q]$ and every $S \subset V(G_i)$ with $|S|=k$.
\end{lemma}
\begin{proof}
    By following the steps of Lemma 3.5 of \cite{Morris2026} (using Lemma~\ref{lem:closedinA} instead of Lemma 5.1 in \cite{Morris2026}), we obtain the result.
\end{proof}

\subsubsection{Deletion step 3}\label{subsubsec:3}
We now bound the number of collision-closed pairs in a set $S$ with respect to $G'$. We require the following lemma, which is a modification of point 5 of Lemma~\ref{lem:closededges}.
\begin{lemma}\label{lem:Ct}
    With high probability, we have
    $$\sum_{J \in \bigcup_i\mathcal{J}_{A_i}}|V(J) \cap T| \cdot \mathbbm{1}[|V(J) \cap T| \geq C] \leq Ct$$
    for every set $T \subset V_A$ with $|T|=t$ and $k/2r \leq t\leq 2k/r$.
\end{lemma}
\begin{proof}
    By the proof of Lemma 5.6 of \cite{Morris2026}, for a fixed set $T$ satisfying the conditions of the lemma, we have $$\P\left[\sum_{J \in \bigcup_i\mathcal{J}_{A_i}}|V(J) \cap T| \cdot \mathbbm{1}[|V(J) \cap T| \geq C] > Ct\right] \leq \sum_{d=1}^t\binom{mq}{d}\binom{Ct}{d}n^{-Ct/16} \leq \binom{n/r}{t}^{-1}n^{-t},$$
    where we have replaced the factor $\binom{m}{d}$ with the factor $\binom{mq}{d}$. The result then follows by a union bound over $|T|$ and the choices of the set $T$.
\end{proof}
Recall the notation $A'$, $B'$, $G'$ and $\pi_A(S)$ from Section~\ref{sec:construction2}. To bound the number of collision-closed pairs in $S \subset V(G')$, we first bound the collision-closed pairs in $T \subset V(A')$.
\begin{lemma}\label{lem:Y_A'}
    With high probability, we have
    $$|E(A'[T])| \leq  2^{-9}\gamma s \cdot t^2$$
    for every set $T \subset V(A')$ with $|T|=t$ and $k/2r \leq t \leq 2k/r$.
\end{lemma}
\begin{proof}
    Throughout the proof, we assume $k/2r \leq t \leq 2k/r$, and that for $T\subset V(A')$, we have $|T|=t$. Now fix a $T \subset V(A')$. For $j \in [mq]$ and $J_j \in \bigcup_i\mathcal{J}_{A_i}$, recall that every $V(J_j)$ is a random subset of $[n/r]$ of size $\ell /r$, and that all $J_j$ are chosen independently. Let $U(T)$ denote the number of indices $j$ for which $|V(J_j) \cap T| \geq 2$. We have
    $$\P(|V(J_j) \cap T| \geq 2) \leq \left[(\ell /r)t\right]^2\left(\frac{1}{n/r} \right)^2 = \frac{t^2}{2^{74}s^2n \log n},$$
    and hence $$\E[U(T)]\leq mq\cdot \frac{t^2}{2^{74}s^2n \log n} = 2^{-30}s \gamma t^2,$$
    by our choice of parameters in (\ref{eq:params}).
    By Chernoff's Inequality, we have
    $$\P(U(T) \geq  2^{-29}s \gamma t^2) \leq \exp  \left(-\Omega(n^{3/4}) \right),$$
    and so the probability that there exists a set $T$ with $U(T)\geq  2^{-29}s \gamma t^2$ is at most
    $$\frac{2k}{r}\binom{n/r}{2k/r}\exp \left(-\Omega(n^{3/4})\right)\leq kn^k\exp \left(-\Omega(n^{3/4})\right)  = o(1).$$
    Hence, with high probability, for every $T$ we have $\frac{C^2}{2}U(T) \leq 2^{-10}s \gamma t^2$.
    
    Now, by Lemma~\ref{lem:Ct}, with high probability, for every $T$ we have 
    $$\sum_{J \in \bigcup_i\mathcal{J}_{A_i}}|V(J) \cap T| \cdot \mathbbm{1}[|V(J) \cap T| \geq C] \leq Ct.$$ Hence, conditioned on the event in Lemma~\ref{lem:Ct}, we have
    \begin{align*}
        \sum_{J \in \bigcup_i\mathcal{J}_{A_i}}|V(J) \cap T|^2 \cdot \mathbbm{1}[|V(J) \cap T| \geq C] &\leq \frac{\ell}{r}\sum_{J \in \bigcup_i\mathcal{J}_{A_i}}|V(J) \cap T| \cdot \mathbbm{1}[|V(J) \cap T| \geq C]\\ &\leq \frac{Ct\ell}{r}\leq 2^{-9}s \gamma t^2.
    \end{align*}
    Hence, with high probability, for every $T$ we have 
    \begin{align*}
    &|E(A'[T])| \leq \frac{C^2}{2}U(T) +  \frac{1}{2}\sum_{J \in \bigcup_i\mathcal{J}_{A_i}}|V(J) \cap T|^2 \cdot \mathbbm{1}[|V(J) \cap T| \geq C] \leq 2^{-9}s \gamma t^2. \qedhere    
    \end{align*}
\end{proof}
We can now bound the number of collision-closed pairs in $S \subset V(G')$. The argument follows closely the proof of Lemma 3.5 of \cite{Morris2026}.
\begin{lemma}\label{lem:alpha}
    With high probability, we have $$|E(G'[S])| \leq 2^{-9}s^{-2} \cdot k^2$$
    for every $S \subset V(G')$ with $|S|=k$.
\end{lemma}
\begin{proof}
    Let $S \subset V(G')$ with $|S|=k$, and define
    $$Z_{A'}(S)=\sum_{i<j}|U_i\cap S| \cdot |U_j \cap S| \cdot \mathbbm{1}[u_iu_j \in E(A')]$$
    and $$Z_{B'}(S)=\sum_{i<j}|W_i\cap S| \cdot |W_j \cap S| \cdot \mathbbm{1}[w_iw_j \in E(B')].$$
    Note that $|E(G'[S])|\leq Z_{A'}(S)+Z_{B'}(S)$, as each edge in $A'$ or $B'$ is replaced by a complete bipartite graph in $G'$. Now we define a random set of vertices $T \subset \pi_A(S)$, where we include each vertex $u_i \in \pi_A(S)$ independently with probability $|U_i \cap S|/r$. Then $\E[|T|]=k/r$, and $$\E\bigg[|E(A'[T])|\bigg]=\sum_{i<j}\frac{|U_i\cap S|}{r} \cdot \frac{|U_j\cap S|}{r} \cdot \mathbbm{1}[u_iu_j \in E(A')]=Z_{A'}(S)/r^2.$$
    Now define $\mathcal{E}$ to be the event that $|T|<k/2r$ or $|T|>2k/r$. By Chernoff's Inequality, we have
    $$\P(\mathcal{E}) \leq \exp\left(-\Omega(k/r)\right).$$
    So by Lemma~\ref{lem:Y_A'}, with high probability we have
    $$\E\bigg[|E(A'[T])|\bigg] \leq \P(\mathcal{E}^c)\cdot \frac{\gamma s}{2^{9}}\cdot \left(\frac{2k}{r}\right)^2+\P(\mathcal{E})\cdot \frac{k^2}{2}\leq 2^{-6}\gamma s  (k/r)^2.$$
    The same bound holds for $\E\big[|E(B'[T])|\big]$, and so with high probability
    \begin{align*}
      &  |E(G'[S])|\leq r^2\cdot 2^{-5}\gamma s  (k/r)^2 \leq 2^{-9}s^{-2}k^2. \qedhere
        \end{align*}
\end{proof}

\subsection{Bounding the size of a $K_s$-free subset}\label{subsec:K_s-free}
In this section, we show that with high probability every set of vertices of size $4k$ in $V(G_i)$ contains a copy of $K_s$ for every $i \in [q]$. To begin, let $T \subset V(A_i)$ and define 
$$Q_{A_i}(T)=\{j \in [m]:K_s \subset J_{j}^{A_i}[T]\}.$$
We will require the following result from \cite{Morris2026}, which shows that $Q_{A_i}(T)$ is large with high probability. We recall that until deletion step 3, the construction of $G_i$ is identical to the construction in \cite{Morris2026}. 
\begin{lemma}[\cite{Morris2026}]\label{lem:K_s}
    For every $T \subset V(A_i)$ with $|T| \geq k$, we have
    $$\P(|Q_{A_i}(T)| \leq m/2) \leq e^{-m}.$$
\end{lemma}
We can now prove the main result of this section.
\begin{lemma}\label{lem:reveal}
    Let $S \subset V(G_i)$, and define the events 
    $$E_1 =\{|E(G'[S])| \leq 2^{-9}s^{-2} k^2\}, \quad E_2^i = \{|X_{A_i^*}(S) \cup X_{B_i^*}(S)| \leq 2^{-7}s^{-2} k^2 \},$$
    and 
    $$E_3^i=\{G_i[S]\text{ is $K_s$-free}\}.$$
    Define $\mathcal{E}_i=E_1 \cap E_2^i \cap E_3^i$.
    If $|\pi_{A}(S)| \geq k$, then
    $$\P(\mathcal{E}_i) \leq e^{-m/16}$$
    for all $i \in [q]$.
\end{lemma}
\begin{proof}
    The proof is similar to the proof of Lemma 3.4 in \cite{Morris2026}, and we point out the crucial changes where they occur. Choose $I \subseteq S$ such that $|I|=k$ and $|\pi_{A}(I)|=k$, and define $T=\pi_{A}(I)$. Fix $i \in [q]$. Let $\pi$ be a uniform random permutation of $[m]$, and for each $0 \leq j \leq m$ and each set $S \subset V(G_i)$, define $X_\pi^{(j)}(S)$ to be the set of edges in $S$ which are closed or collision closed after revealing $\{A_d,B_d:d \in [q] \setminus \{i\}\}$, $B_i$ and $J_{\pi(1)}^{A_i}, \ldots,J_{\pi(j)}^{A_i}$. For each $j \in Q_{A_i}(T)$, choose uniformly at random (from all available choices) a set $S_j \subset I$ such that $J_j^{A_i*}[S_j]\cong K_s$. Now define the quantity
    $$Y_\pi=\sum_{j:\pi(j) \in Q_{A_i}(T)}\mathbbm{1}[X_{\pi}^{(j-1)}(S_{\pi(j)}) \neq \emptyset],$$
    which counts the number of sets $S_j$ that contain a closed or collision closed edge at the moment that they are exposed (according to the order $\pi$). We require the following observation.
    \begin{observation}
        If $G_i[I]$ is $K_s$-free, then
        $$\E_\pi[Y_\pi]\geq \frac{|Q_{A_i}(T)|}{3}.$$
    \end{observation}
    \begin{proof}
        As $G_i[I]$ is $K_s$-free, for each $j \in Q_{A_i}(T)$, the clique with vertex set $S_j$ must have an edge $e$ deleted from it during one of the three deletion steps. By the proof of Claim 4.2 of \cite{Morris2026}, if $e$ is deleted in deletion step 1 or 2, then with probability at least $1/3$, $e$ was closed at the moment that $J_{j}^{A_i}$ was revealed. Also, if $e$ is deleted in deletion step 3, then $e$ is collision closed by $A_d$ or $B_d$ for $d \neq i$, and hence was closed when $J_{j}^{A_i}$ was revealed. Thus the claim follows.
    \end{proof}
    Let us write $p_i = \P_\pi(Y_\pi \geq |Q_{A_i}(T)| / 6)$. Now, since $Y_\pi \leq |Q_{A_i}(T)|$, on the event $E_3^i$ we have 
    $$\frac{|Q_{A_i}(T)|}{3} \leq \E_\pi[Y_\pi] \leq p_i|Q_{A_i}(T)| + (1-p_i)\frac{|Q_{A_i}(T)|}{6},$$
    which implies that $p_i \geq 1/6$. 
    Now, on the event $\mathcal{E}_i \cap \{|Q_{A_i}(T)| \geq m/2\}$, we have $|Q_{A_i}(T)|/6 \geq m/12$, and hence
    $$\P_\pi(Y_\pi \geq m/12) \geq \P_\pi(Y_\pi \geq |Q_{A_i}(T)|/6) \geq 1/6.$$
    Thus we have
    $$\mathbbm{1}[\mathcal{E}_i \cap \{|Q_{A_i}(T)| \geq m/2\}] \leq 6\E_\pi\big[\mathbbm{1}[E_1\cap E_2^i\cap \{Y_\pi \geq m/12\}]\big],$$
    and so 
    $$\P(\mathcal{E}_i \cap \{|Q_{A_i}(T)| \geq m/2\}) \leq 6\E_\pi[\P(E_1\cap E_2^i\cap \{Y_\pi \geq m/12\})].$$
    Now, to bound the inner probability, we will partition the event according to the set $Q_{A_i}(T)$, and reveal the elements of $\mathcal{J}_{A_i}$ in the order $\pi$, conditioning on the events $\{S_j \subset I\}$ for each $j \in Q_{A_i}(T)$, and on the event that $J_{j}^{A_i}[T]$ is $K_s$-free for each $j \notin Q_{A_i}(T)$. Note that all copies of $K_s$ in $J_j^{A_i*}$ are equivalent, so by symmetry we may fix any of them to be the pre-image of $S_j$. Moreover, since $|\pi_A(I)|=|I|$, under this conditioning $S_j$ is a uniform subset of $I$ of size $s$. Now, let $\mathcal{F}_{j-1}^\pi$ be the $\sigma$-algebra generated by $\{A_d,B_d:d \in [q] \setminus \{i\}\}$, $B_i$ and $J_{\pi(1)}^{A_i}, \ldots,J_{\pi(j-1)}^{A_i}$. Therefore if $E_1 \cap E_2^i$ holds, then 
    $$\P(X_\pi^{(j-1)}(S_{\pi(j)}) \neq \emptyset \mid \mathcal{F}_{j-1}^\pi) \leq (2^{-9}+2^{-7})s^{-2}k^2 \binom{s}{2}\binom{k}{2}^{-1} \leq 2^{-9}+2^{-7}$$
    for each $j \in [m]$ such that $\pi(j) \in Q_{A_i}(T)$. By repeating the end of the proof of Lemma 3.4 in \cite{Morris2026} (substituting $2^{-9}+2^{-7}$ in place of $2^{-7}$), we have 
    $$\P(\{|Q_{A_i}(T)| \geq m/2\} \cap \mathcal{E}_i) \leq 6e^{-m/12}.$$
    By applying Lemma~\ref{lem:K_s}, we obtain the result.
\end{proof}
We now prove \Cref{thm:packing2} (following the proof of Theorem 3.1 in \cite{Morris2026}).
\begin{proof}[Proof of \Cref{thm:packing2}]
    By Observation~\ref{obs:proj} and Lemmas~\ref{lem:alpha}, \ref{lem:beta} and \ref{lem:reveal}, we have
    \begin{align*}
     &   \P\left(\exists i \in [q], S \subset V(G_i) : |S|=4k \text{ and } K_s \not \subseteq G_i[S]  \right) \leq q\binom{n}{k}e^{-m/16}+o(1)=o(1).\qedhere
        \end{align*}
\end{proof}

\section{Proof of Theorem~\ref{thm:packing}}\label{sec:2}
This section builds on graphs constructed in~\cite{Hefty2026}. Therefore, we  retain the structure and notation used in \cite{Hefty2026} when possible.

\subsection{The construction of $G_1,\ldots,G_q$}\label{sec:construction}
For the sake of readability, we omit floors and ceilings when they are inconsequential. For any $n$ and $\epsilon>0$, we define 
\begin{equation}\label{eq:params2}
    p =\beta \sqrt{\frac{\log n}{n}}, \quad s=\log^2n, \quad m=\frac{n}{s}, \quad k=\kappa\sqrt{n \log n}, \quad  q=\frac{1}{2\beta}\sqrt{\frac{n}{\log n}},
\end{equation}
where $\beta = \frac{1}{\sqrt{3}}$ and $\kappa=2\beta(1+\epsilon)=\frac{2}{\sqrt{3}}(1+\epsilon)$. We note that these parameters are nearly identical to \cite{Hefty2026}, with the exception of our choices of $\beta$ and $\kappa$ (and our addition of $q$). To construct $G_1,\ldots,G_q$, we perform the following steps. We remark that with the exception of step 7c, the construction of one $G_i$ defaults to the construction in \cite{Hefty2026}.
\begin{enumerate}
    \item Sample two independent copies of the random graph: $\Gamma_R,\Gamma_B \sim G(m,qp)$. Define $V_R=V(\Gamma_R)=\{r_1,\ldots,r_m\}$ and $V_B=V(\Gamma_B)=\{b_1,\ldots,b_m\}$. These will be called the red graph and blue graph respectively.
    \item For each edge in $\Gamma_R,\Gamma_B$, (independently) label it uniformly at random with the labels~$[q]$. Let $\ell(e)$ denote the label of an edge $e\in E(\Gamma_R),E(\Gamma_B)$.
    \item Let $V(\Gamma)=\{v_1,\ldots,v_n\}$ and choose an injective function $\pi:V(\Gamma) \to V_R \times V_B$ uniformly at random.
    \item Define the red and blue projections $\pi_R:V(\Gamma)\to V_R$, $\pi_B:V(\Gamma)\to V_B$ by $(\pi_R(v_i),\pi_B(v_i))=\pi(v_i)$ for all $i$. For a set $X\subseteq V(\Gamma)$, we define the sets $\pi(X),\pi_R(X),\pi_B(X)$ as the images of the sets under these maps. 
    \item Define an edge multiset $\widetilde{E}(\Gamma)=\widetilde{E}_R(\Gamma) \cup \widetilde{E}_B(\Gamma)$, where 
    \begin{align*}
        \widetilde{E}_R(\Gamma)&=\{v_iv_j:\pi_R(v_i)\pi_R(v_j)\in E(\Gamma_R)\},\\
        \widetilde{E}_B(\Gamma)&=\{v_iv_j:\pi_B(v_i)\pi_B(v_j)\in E(\Gamma_B)\}.
    \end{align*}
    Additionally, label each red edge $v_iv_j \in \widetilde{E}_R(\Gamma)$ with $\ell(\pi_R(v_i)\pi_R(v_j))$, and similarly for any blue edge $v_iv_j \in \widetilde{E}_B(\Gamma)$. We will call a subgraph of $\Gamma$ mono-coloured (mono-labelled) if each of its edges has the same colour (label), and multi-coloured (multi-labelled) otherwise. For an edge $e=v_iv_j\in \widetilde{E}_R(\Gamma)$, we define $\pi_R(e)=\pi_R(v_i)\pi_R(v_j)$ and similarly for $\pi_B(e)$.
    \item Order all pairs $r_ir_j \in \binom{V_R}{2}$ lexicographically, and similarly for pairs $b_ib_j \in \binom{V_B}{2}$ (i.e. compare first their smallest index, then compare their largest index). For edges $e_1,e_2 \in \widetilde{E}_R(\Gamma)$, we say $e_1<e_2$ if $\pi_R(e_1)<\pi_R(e_2)$, and similarly for edges in $\widetilde{E}_B(\Gamma)$.
    \item 
    To obtain $E(\Gamma)$, we perform the following deletions, with steps 7a and 7b being performed simultaneously.
    \begin{enumerate}
        \item From every mono-labelled mono-coloured triangle, we delete the lexicographically last edge.
        \item From every mono-labelled multi-coloured triangle, we delete the edge whose colour appears once in the triangle.
        \item From every red-blue multi-edge (with distinct labels), we delete one of its edges uniformly at random.
    \end{enumerate}
    \item For $i\in [q]$, define $G_i\subseteq \Gamma$ to be the subgraph of $\Gamma$ with vertex set $V(\Gamma)$ and edge set $\{f \in E(\Gamma): \ell(f)=i\}$.   
\end{enumerate}
We note that our method used to ensure that the collection is pairwise edge-disjoint (namely step 7c) differs from the method in \Cref{sec:ge3}. Here, for each pair\footnote{Crucially, unlike in \Cref{sec:ge3}, this construction admits edges of multiplicity at most two.} of overlapping edges, we retain one edge uniformly at random, rather than deleting both edges. At the cost of a more detailed analysis, this allows us to maintain a higher edge density in each $G_i$, which ultimately results in a lower independence number for each $G_i$.

By construction, the graphs $G_1,\ldots,G_q$ form a collection of edge-disjoint triangle-free subgraphs of $\Gamma$ (if any graph $G_i$ contains a multi-edge, we collapse the multi-edge into a single edge). Additionally, if we disregard step 7c, each $G_i$ is distributed identically to the construction in \cite{Hefty2026}. The addition of step 7c (and the modifications to $\beta$) results in the increase of the independence number of each graph by a factor of $\frac{2}{\sqrt{3}}$. The remainder of the proof is dedicated to proving that $\alpha(G_i)<\frac{2}{\sqrt{3}}(1+\epsilon)\sqrt{n \log n}$ with high probability for all $i \in [q]$.

Following the approach in \cite{Hefty2026}, we will utilise the following parameter hierarchy throughout the paper
$$0 \ll  \frac{1}{n_0}  \ll \epsilon_2 \ll \epsilon_1 \ll\epsilon \ll 1.$$
That is, for any sufficiently small $\epsilon>0$, we choose $\epsilon_1$ sufficiently small, then choose $\epsilon_2$ sufficiently small, then choose $n_0$ sufficiently large so that certain inequalities hold for all $n \geq n_0$. We will use $o(1)$ notation to refer to the asymptotics as $n$ grows.

For $i \in [q]$, let $I\subseteq V(G_i)$ with $|I|=k$ denote a potential independent set of size~$k$, and let $\mathcal{B}_{I,i}$ denote the event that $I$ is an independent set in $G_i$. We will show that $\P(\mathcal{B}_{I,i}\cap \mathcal{R}_i')=o\left(q^{-1}\binom{n}{k}^{-1}\right)$ for any fixed $I$ and $i$ (where $\mathcal{R}_i'$ is a good event that we define shortly). Then, we will establish \Cref{thm:packing} by a union bound across all independent sets $I$ and subgraphs $G_i$. 

As each $G_i$ is distributed identically to the construction in \cite{Hefty2026} (with some extra edge deletions in step 7c defined independently of $i$), the graph $G_i$ is distributed identically for all $i$. Hence we consider $i=1$ for ease of notation. In particular, we define $G_R\subseteq \Gamma_R$ to be the graph on vertex set $V_R$ and edge set $\{e \in E(\Gamma_R): \ell(e)=1\}$, and similarly for $G_B \subseteq \Gamma_B$. Additionally, we define $G \subseteq \Gamma$ to be the graph on vertex set $V(\Gamma)$ and edge set $\{ f \in E(\Gamma): \ell(f)=1\}$. Finally, define $\mathcal{B}_I=\mathcal{B}_{I,1}$. 

In Section~\ref{sec:safe}, we bound the number of edges that are deleted during step 7. To do so, we bound the number of edges deleted in steps 7a and 7b using arguments from \cite{Hefty2026}, and then apply a standard concentration argument to bound the number of edges deleted in step 7c. Following this, we use a similar revealing procedure to \cite{Hefty2026} to show that $I$ is independent with sufficiently small probability.

\subsection{Bounding the number of deleted edges}\label{sec:safe}


In this section, we prove an auxiliary lemma before bounding the number of deleted edges. It is useful to reframe the randomness in steps 1, 2 and 7c of our construction as follows. We note that this reformulation gives the same distribution as the construction in Section~\ref{sec:construction}.
\begin{itemize}
    \item Steps 1 and 2: Construct the graphs $\Gamma_R$ and $\Gamma_B$ as follows. Define $V_R=V(\Gamma_R)=\{r_1,\ldots,r_m \}$ and $V_B=V(\Gamma_B)=\{b_1,\ldots,b_m\}$. For each pair $e \in \binom{V_R}{2} \cup \binom{V_B}{2}$, generate independently $X_e \sim \operatorname{Ber}(p)$ and $Y_e\sim \operatorname{Ber}(\frac{(q-1)p}{1-p})$. If $X_e=1$, make $e$ an edge and give it label 1. If $X_e=0$ and $Y_e=1$, make $e$ an edge and give it a label from $\{2,\ldots,q\}$ uniformly at random.
    \item Step 7c: For each pair $f \in \binom{V(\Gamma)}{2}$, sample $Z_f \sim \operatorname{Ber}(1/2)$. For every red-blue multi-edge (with distinct labels), delete the red edge if $Z_f=0$ and delete the blue edge if $Z_f = 1$.
\end{itemize}
 We now adapt the notion of open and closed pairs from \cite{Hefty2026}. Fix $I \subset V(G)$. We call a pair $f \in \binom{I}{2}$ \textit{closed} if $f \in \binom{N_r(v_j)}{2}\cup \binom{N_b(v_j)}{2}$ for some $j\in [n]$ (where $N_r(v_j)$ and $N_b(v_j)$ represent the red and blue neighbourhoods of $v_j$ in $G$ respectively, before the edge deletions in step 7), and \textit{open} otherwise. Let $C(I)$ denote the set of closed pairs in $G$ (with respect to $I$). The open pairs represent the pairs in $I$ for which edges (if present) will not be deleted in steps 7a and 7b. We call a pair $e \in \binom{\pi_R(I)}{2}\cup\binom{\pi_B(I)}{2}$ \textit{closed} if $e \in \pi_R(C(I)) \cup \pi_B(C(I))$, and \textit{open} otherwise. 
 As the presence of an edge in $G$ is ultimately determined by $G_R\cup G_B$, we will bound the number of open pairs in $\pi_R(I) \cup \pi_B(I)$.

Now, we develop some notation to deal with the edges deleted in step 7c. We will define this notation for the red graph first. For each pair $e \in \binom{\pi_R(I)}{2}$, we choose arbitrarily a pair $f \in \binom{I}{2}$ such that $\pi_R(f)=e$, and call $f$ the \textit{representative} of $e$ in $I$. Now, we call $e$ \textit{label-deleted} if $Y_{\pi_B(f)}=1$ and $Z_f=0$ (if $\pi_B(f)$ is not a pair, then $e$ is trivially not label-deleted). The notation for the blue graph follows symmetrically (by replacing the condition $Z_f=0$ with $Z_f=1$). 

We note two important details about the above definitions. Firstly, as the $(X_e)$, $(Y_e)$ and $(Z_f)$ random variables are independent, the set of closed pairs and the set of label-deleted pairs are independent random sets (conditional on $\pi$). Secondly, an edge $e$ may be classed as label-deleted, even if its chosen representative $f$ is not deleted in step 7c (for example, $f$ may be part of a multi-edge with both edges labelled 1). By loosening our definition of a label-deleted edge, we obtain independence between the two types of deleted edges. This simplifies the analysis of the closed pairs. 



We now unify the above two notions of deletion. We call a pair $e \in \binom{\pi_R(I)}{2}\cup\binom{\pi_B(I)}{2}$ \textit{safe} if it is open and it is not label-deleted. 
We note that if a safe pair is an edge, then $I$ necessarily contains an edge, and is not independent. As a result, lower bounding the number of safe pairs will allow us to upper bound the probability that $I$ is independent. To this end, we define the following function (borrowed from \cite{Hefty2026}) to count the number of open pairs in $\binom{\pi_R(I)}{2}\cup\binom{\pi_B(I)}{2}$.
\begin{multline*}
f(\ell_R, \ell_B) =  {\ell_R \choose 2} + {\ell_B \choose 2} -  \min\left\{ \binom{k-\ell_R}{2} , \binom{pn}{2}+\binom{k-\ell_R-pn}{2}\right\}
-\\ \min\left\{ \binom{k-\ell_B}{2} , \binom{pn}{2}+\binom{k-\ell_B-pn}{2}\right\}.
\end{multline*}
As the number of open pairs in $G$ is identical (up to a constant factor) to the number of open pairs in the construction in \cite{Hefty2026}, we will repeat their analysis. They show that an event holds with high probability, and then conditioned on this event, they obtain a deterministic lower bound on the number of open pairs in terms of the function $f(|\pi_R(I)|,|\pi_B(I)|)$. In our case, it suffices to show that this event holds with sufficiently high probability to allow a union bound across all labels, as we then reapply their arguments to obtain the exact same deterministic lower bound (conditioned on the said event). As such, we define the event $\mathcal{R}=\mathcal{D}\cap \mathcal{S} \cap \mathcal{M}$, and refer the reader to \cite{Hefty2026} for the exact definition of $\mathcal{D},\mathcal{S}$ and $\mathcal{M}$. We begin by showing that $\mathcal{R}$ holds with sufficiently high probability.


\begin{lemma}\label{lem:R}
    We have $\P(\mathcal{R})=1-o(q^{-1})$. Additionally, Lemmas 3.2 and 3.5 of \cite{Hefty2026} hold for our construction.
\end{lemma}
\begin{proof}
    Firstly, we note that our alterations of $\beta$ and $\kappa$ do not affect any of the arguments in Lemmas 3.1-3.5 of \cite{Hefty2026}. Additionally, we note that the proof of Lemma 3.1 shows that $\P(\mathcal{D})=1-o(q^{-1})$, and that the proofs of Lemmas 3.3-3.4 show that $\P(\mathcal{S})=1-o(q^{-1})$ and $\P(\mathcal{M})=1-o(q^{-1})$. Finally, the proofs of Lemmas 3.2 and 3.5 are unchanged from their original formulation in \cite{Hefty2026}. Hence the result follows.
\end{proof}

Define $x_I=f(|\pi_R(I)|,|\pi_B(I)|)-9\epsilon_1k^2$. By the proof in \cite{Hefty2026}, conditioned on $\mathcal{R}$, we have the following deterministic consequences. Firstly, there are at least $x_I$ open pairs for all $I \subseteq V(G)$ with $|I|=k$. Secondly, we have $|\pi_R^{-1}(v)| \leq 2\log^2n$ for all $v \in V_R$  and $|\pi_B^{-1}(v)| \leq 2 \log^2n$ for all $v \in V_B$.

Now let $\mathcal{G}$ be the event that for all $I \subseteq V(G)$ with $|I|=k$,  $\binom{\pi_R(I)}{2}\cup\binom{\pi_B(I)}{2}$ contains at least $\frac{3}{4}f(|\pi_R(I)|,|\pi_B(I)|)-9\epsilon_1k^2$ safe pairs. Define $\mathcal{R}' = \mathcal{G} \cap \mathcal{R}$. The following lemma will show that $\mathcal{R}'$ holds with sufficiently high probability. As a result, we obtain a lower bound on the number of safe pairs in $\binom{\pi_R(I)}{2}\cup\binom{\pi_B(I)}{2}$. As an edge that is safe cannot be deleted, this will hence provide an upper bound on the number of deleted edges.
\begin{lemma}\label{lem:safe}
    We have $\P(\mathcal{R}')=1-o(q^{-1})$.
\end{lemma}
\begin{proof}
    We begin by noting that
    $$\P(\mathcal{R}') = \P(\mathcal{G} \mid \mathcal{R})\P(\mathcal{R}),$$
    so that it suffices to show that $\P(\mathcal{G} \mid \mathcal{R})=1-o(q^{-1})$ (as $\P(\mathcal{R})=1-o(q^{-1})$ by Lemma~\ref{lem:R}).

    Fix an $I \subseteq V(G)$ with $|I|=k$, and let $S$ denote the number of safe pairs with respect to $I$. From now on, we condition on the event $\mathcal{R}$, and reveal $\pi$ and $(X_e)$ (where $e$ ranges over all elements in $\binom{V_R}{2}\cup \binom{V_B}{2}$). To prove the bound, we will apply a concentration inequality from Janson (see \cref{thm:janson}). If $x_I \leq 0$, then $\mathcal{G}$ holds trivially, so assume $x_I>0$. Let $e_i$ enumerate the pairs in $\binom{\pi_R(I)}{2}\cup\binom{\pi_B(I)}{2}$ in a fixed deterministic order. Let $\widetilde{S}$ denote the number of safe pairs in the first $x_I$ open pairs, and let $S_i$ denote the event that $e_i$ is safe. We recall that a pair is safe if it is open and not label-deleted. As the closed pairs and the label-deleted pairs are independent (conditional on $\pi$), we have
    \begin{align*}
        \E[\widetilde{S} \mid \mathcal{R}, \pi,(X_e) ]&= \sum\P(S_i\mid e_i \text{ is open}, \pi, (X_e))=\sum\P(e_i \text{ is not label-deleted} \mid \pi, (X_e)) \\
        &\geq x_I\left (1-\frac{(q-1)p}{2(1-p)}\right) = x_I\left(1-\frac{1-2p}{4(1-p)}\right):=x_I\gamma,
    \end{align*}
    where $\sum$ is over the first $x_I$ open pairs in $\binom{\pi_R(I)}{2}\cup\binom{\pi_B(I)}{2}$, and we have substituted $qp =\frac{1}{2}$ (which follows from (\ref{eq:params2})). Now, for a fixed $e \in \binom{\pi_R(I)}{2}\cup\binom{\pi_B(I)}{2}$ and its representative $f \in \binom{I}{2}$, the event that $e$ is safe depends on $Y_{\pi_B(f)}$ (or $Y_{\pi_R(f)}$), and $Z_f$. As we choose one representative $f$ for each pair in $\pi_R(I)\cup\pi_B(I)$, and as $|\pi_R^{-1}(v)| \leq 2\log^2n$ and $|\pi_B^{-1}(v)| \leq 2\log^2n$, the dependency graph for the indicator variables $\mathbbm{1}_{S_i}$ has maximum degree at most $4\log^4 n+1$. Hence, by applying Theorem~\ref{thm:janson}, we have
    \begin{align*}
        \P(S \leq 3x_I/4-\epsilon_1k^2 \mid \mathcal{R}, \pi, (X_e)) &\leq \P(\widetilde{S} \leq 3x_I/4-\epsilon_1k^2 \mid \mathcal{R}, \pi, (X_e))  \\
        & \leq \P(\widetilde{S} \leq x_I\gamma-\epsilon_1k^2 \mid \mathcal{R}, \pi, (X_e))\\ 
        &\leq \exp\left(-\frac{2\epsilon_1^2k^4}{(4\log^4n+2)x_I} \right) \\
        &\leq \exp\left(-\frac{2\epsilon_1^2k^2}{4\log^4n+2}\right) =o\left(q^{-1}\binom{n}{k}^{-1}\right),
    \end{align*}
    where we have bounded $x_I \leq k^2$. By applying a union bound over all choices of $I$, the result follows.
\end{proof}

\subsection{Bounding the independence number}\label{sec:indep}

For integers $\ell_R,\ell_B\in [k]$ with $\ell_R\cdot\ell_B\ge k$, let $\mathcal{S}_{I,\ell_R,\ell_B}$ denote the event that $|\pi_R(I)| = \ell_R$ and $|\pi_B(I)| = \ell_B.$ By conditioning on the size of the projections of $I$, we obtain the following bound on the probability that $I$ is independent. We recall that $\mathcal{B}_I$ denotes the event that $I\subset V(G)$ is an independent set in $G$.

\begin{lemma}\label{lem:4.1}
    Assuming $n \geq n_0$, we have
    $$\P(\mathcal{B}_I \cap \mathcal{R}' \mid \mathcal{S}_{I,\ell_R,\ell_B}) \leq \exp\left(-\frac{3}{4}p(f(\ell_R,\ell_B) - \epsilon^3k^2)\right).$$
\end{lemma}
\begin{proof}
    We use the same revealing procedure as the start of Section 4 in \cite{Hefty2026} with a single modification. Specifically, we perform steps 1-4 identically. Then, following step 4, we reveal all of the $Y_e$ and $Z_f$ random variables, and in turn reveal $X_e$ for any label-deleted pair $e$. Then, by combining Lemma~\ref{lem:safe} and the arguments in \cite{Hefty2026} (section 4), we have at least $\frac{3}{4}f(|\pi_R(I)|,|\pi_B(I)|)-10\epsilon_1k^2$ safe unrevealed pairs at this point. We then repeat the proof of Lemma 4.1 in \cite{Hefty2026}, where we replace the $f(|\pi_R(I)|,|\pi_B(I)|)-10\epsilon_1k^2$ unrevealed open pairs with the $\frac{3}{4}f(|\pi_R(I)|,|\pi_B(I)|)-10\epsilon_1k^2$ unrevealed safe pairs.
\end{proof}

We now remove the dependence on $\pi$.
\begin{lemma}\label{lem:indep}
We have
$$\P(\mathcal{B}_{I}\cap\mathcal{R}')=o\left(q^{-1}\binom{n}{k}^{-1}\right).$$
\end{lemma}

\begin{proof}
Note that, since $\pi$ is a uniform random injective map, $\pi(I)$ is a uniformly chosen $k$-subset of $V_R\times V_B$. For any $\ell_R,\ell_B\in[k]$ with $\ell_R\ell_B\geq k$, write
$$\ell_R=x_Rk,\qquad \ell_B=x_Bk.$$
As in the proof of Lemma 4.2 of \cite{Hefty2026}, we have
\begin{equation}\label{eq:final}
    q\binom{n}{k}\P(\mathcal{B}_I\cap\mathcal{R}') \leq \max_{\ell_R,\ell_B}\, \left\{\exp\left( -\frac{1-x_R-x_B}{2}k\log n +o(k\log n) \right) \P(\mathcal{B}_I\cap\mathcal{R}'\mid \mathcal{S}_{I,\ell_R,\ell_B})\right\}.
\end{equation}
We consider three cases according to the value of $x_R+x_B$. Suppose first that $x_R+x_B\leq 1-\frac{\epsilon}{2}.$ Using the trivial bound $\P(\mathcal{B}_I\cap\mathcal{R}'\mid \mathcal{S}_{I,\ell_R,\ell_B})\leq 1,$ we obtain that the right-hand side of $(\ref{eq:final})$ is at most 
$$\exp\left(-\frac{\epsilon}{4}k\log n+o(k\log n)\right)=o(1).$$
Now suppose that $x_R+x_B\geq 1+\frac{\epsilon}{2}.$ Then, by Lemma~\ref{lem:4.1}, we have that the right-hand side of $(\ref{eq:final})$ is at most 

\begin{align*}
&\ \ \ \,\exp\Bigg(\left(\frac{x_R+x_B-1}{2}-\frac34\beta\kappa (x_R+x_B-1-\epsilon^3)\right)k\log n+o(k\log n)\Bigg)\\
&=\exp\left(-\frac{\epsilon}{2}\left(x_R+x_B-1-\epsilon^2-\epsilon^3\right)k\log n+o(k\log n)\right)\\
&\leq\exp\left(-\frac{\epsilon^2}{4}(1-2\epsilon-2\epsilon^2)k\log n
+o(k\log n)\right)\\
&=o(1).
\end{align*}

Finally, suppose that $1-\frac{\epsilon}{2}<x_R+x_B<1+\frac{\epsilon}{2}.$ We may assume by symmetry that $x_B\leq x_R$. Hence $x_B\leq\frac{x_R+x_B}{2}<\frac12+\frac{\epsilon}{4}.$ Also, we have $\frac{pn}{k}=\frac{\beta}{\kappa}=\frac{1}{2(1+\epsilon)}.$ For $\epsilon>0$ sufficiently small, $1-x_B>\frac12-\frac{\epsilon}{4}>\frac{1}{2(1+\epsilon)},$ and therefore $k-\ell_B>pn.$
Consequently, $$
\binom{k-\ell_B}{2}>\binom{pn}{2}+\binom{k-\ell_B-pn}{2}.$$
Thus, by Lemma~\ref{lem:4.1}, the right-hand side of (\ref{eq:final}) is at most
\begin{align}
&\ \ \ \, \exp\Bigg(-\frac{1-x_R-x_B}{2}\,k\log n\notag\\&-\frac34p\bigg(\binom{\ell_R}{2}+\binom{\ell_B}{2}-\binom{k-\ell_R}{2}-\binom{pn}{2}-\binom{k-\ell_B-pn}{2}-\epsilon^3k^2\bigg)+o(k\log n)\Bigg) \notag\\
&=\exp\Bigg(-\frac{1-x_R-x_B}{2}\,k\log n\notag\\&-\frac{1+\epsilon}{2}\bigg(x_R+x_B-1-\frac{1}{4(1+\epsilon)^2}+\frac{1}{2(1+\epsilon)}-\frac{x_B}{2(1+\epsilon)}-\epsilon^3\bigg)k\log n+o(k\log n)\Bigg)\notag \\
&=\exp\Bigg(\frac{1}{2}\bigg(\frac{1}{4(1+\epsilon)^2}+\frac{x_B-1}{2(1+\epsilon)}+\epsilon^3\notag\\&+\epsilon\left(1-x_R-x_B+\frac{1}{4(1+\epsilon)^2}+\frac{x_B-1}{2(1+\epsilon)}+\epsilon^3\right)\bigg)k\log n+o(k\log n)\Bigg). \label{eq:final2}
\end{align}

Now, since $x_B<\frac{2+\epsilon}{4}$ and $1-x_R-x_B<\frac{\epsilon}{2}$, we have that the last term in (\ref{eq:final2}) is at most
\begin{align*}
&\ \ \ \,\exp\Bigg(\frac{1}{2}\bigg(\frac{1}{4(1+\epsilon)^2}+\frac{\epsilon-2}{8(1+\epsilon)}+\epsilon^3\\&+\epsilon\left(\frac{\epsilon}{2}+\frac{1}{4(1+\epsilon)^2}+\frac{\epsilon-2}{8(1+\epsilon)}+\epsilon^3\right)\bigg)k\log n+o(k\log n)\Bigg) \\
&=\exp\left(\frac{1}{8(1+\epsilon)}\left(1-\frac{1+\epsilon}{2}+\frac{\epsilon^2-1}{2}+2\epsilon^2(1+\epsilon)(1+2\epsilon+2\epsilon^2)\right)k\log n+o(k\log n)\right) \\
&=\exp\left(\frac{1}{8(1+\epsilon)}\left(-\frac{\epsilon}{2}+\epsilon^2(\frac{1}{2}+2(1+\epsilon)(1+2\epsilon+2\epsilon^2))\right)k\log n+o(k\log n)\right) \\
&=o(1),
\end{align*}
where the last equality holds for $\epsilon>0$ sufficiently small.
\end{proof}
We now prove \Cref{thm:packing}.
\begin{proof}[Proof of \Cref{thm:packing}]
    Let $\mathcal{R}'_i$ denote the event $\mathcal{R}'$ for the graph $G_i$. By Lemmas~\ref{lem:safe} and \ref{lem:indep}, we have
    \begin{align*}
        \P\left(\bigcup_{i=1}^q\bigcup_{I\in \binom{V(G)}{k}}\mathcal{B}_{I,i} \right) &\leq \P\left(\bigcup_{i=1}^q\bigcup_{I\in \binom{V(G)}{k}}\mathcal{B}_{I,i}\cap \mathcal{R}'_{i} \right) + \P\left(\bigcup_{i=1}^q\bigcup_{I\in \binom{V(G)}{k}}\mathcal{B}_{I,i}\cap(\mathcal{R}'_{i})^c  \right)\\
        &\leq \sum_{i=1}^q\sum_{I\in \binom{V(G)}{k}}\P(\mathcal{B}_{I,i}\cap \mathcal{R}'_{i}) + \sum_{i=1}^q\P((\mathcal{R}'_{i})^c)\\
        &=o(1).
    \end{align*}
    Consequently, with high probability, we have $\alpha(G_i) \leq \frac{2}{\sqrt{3}}(1+\epsilon)\sqrt{n \log n}$ for each $i \in [q]$. By construction, each $G_i$ is triangle-free, and the collection of $G_i$ for $i \in [q]$ is edge-disjoint. Hence \cref{thm:packing} follows.
\end{proof}

\section{Conclusion}

In Section~\ref{sec:ge3}, we applied Theorem~\ref{thm:colourpattern} to a sequence of $q$ pairwise edge-disjoint copies of the $f_{s,s+1}(n)$ upper bound random graph construction. To apply this theorem, we require the condition $\alpha_s(G_i)<n/q$ to be satisfied for all $i \in [q]$. As such, we note that any improvement (using Theorem~\ref{thm:colourpattern}) to the constant appearing in the upper bound of Theorem~\ref{thm:asymp} would require a smaller $\alpha_s(G_i)$ (ie. an improved constant in the upper bound for $f_{s,s+1}(n)$).

As a result, our focus was on packing sufficiently many graphs to apply \Cref{thm:colourpattern}, and we did not optimise the density of the packing. Consequently, the graphs $G_1,\ldots,G_q$ cover only a small constant fraction of the edges of $K_n$. As an extension of this packing, we may consider the following question. For which $t,\delta>0$ are we able to obtain a packing of $K_{s+1}$-free graphs $G_1,\ldots,G_q$ such that $\sum_{i=1}^q|E(G_i)| \geq (1-\delta)\binom{n}{2}$ and $\alpha_s(G_i) \leq t$ for all $i \in [q]$? We note that this question in the case $s=2$ was considered by Guo and Warnke \cite{Guo2020}, where they showed that for any $\delta>0$ there exists a $C_\delta > 0$ for which $t=C_\delta \sqrt{n \log n}$ admits such a packing.

 In Section~\ref{sec:2}, to obtain our upper bound of $s_q(K_3) \leq (8/3+o(1))q^2 \log q$, we pack sufficiently many copies of a triangle-free graph with small independence number. However, during the packing process, we must delete some edges and inflate the independence number of each copy of the graph. If we assume that the triangle-free graph constructed in \cite{Hefty2026} has the smallest independence number possible (as conjectured, for example, in \cite{Hefty2026}), and that there exists an optimal packing method (that does not inflate the independence number), then we would achieve an upper bound of $(2+o(1))q^2 \log q$ on $s_q(K_3)$. It is unclear whether this leading constant would be optimal, or whether such an optimal packing exists.

Finally, suppose that $f_{s,s+1}(q) \sim c_s\sqrt{q \log q}$, and that an optimal packing of $f_{s,s+1}(q)$ upper bound graphs existed. Then, by Lemma~\ref{lem:explicitlower} and Theorem~\ref{thm:colourpattern}, we would have $$\left(\frac{c_s^2}{2}+o(1) \right)q^2 \log q \leq s_q(K_{s+1}) \leq \left(2c_s^2+o(1) \right)q^2 \log q.$$
As such, the methods in this paper can only determine $s_q(K_{s+1})$ up to a constant factor of $4+o(1)$ (as a function of $f_{s,s+1}(q)$). It is also unclear which (if any) of the two bounds is tight.

\bigskip

\noindent
{\bf Acknowledgements.}
We would like to thank Florian Pfender for a helpful discussion.
The first author was supported by the Commonwealth through an Australian Government Research Training Program Scholarship [DOI: https://doi.org/10.82133/C42F-K220]. The second author was partially supported by the Australian Research Council (DP220103074, DP250101611).

\medskip

\noindent
{\bf AI statement.}
AI was used for a literature review, for technical help in \Cref{lem:safe}, and to check for correctness. All mathematical ideas and writing are human.

\bibliographystyle{abbrv}
\bibliography{references}
\appendix

\section{Appendix}
We have the following theorem from \cite{Janson}.
\begin{theorem}[Janson's inequality for a dependency graph]\label{thm:janson} 
    Let $A$ be a finite index set, and let
    $$
        X := \sum_{\alpha \in A} Y_\alpha,
    $$
    where, for each $\alpha \in A$,
    $$
        Y_\alpha \sim \operatorname{Ber}(p_\alpha)
    $$
    for some $p_\alpha \in (0,1)$.

    Suppose that $\Gamma$ is a dependency graph for the family
    $\{Y_\alpha\}_{\alpha \in A}$; that is, $\Gamma$ is a graph with
    vertex set $A$ such that, for every $\alpha \in A$ and every
    $B \subseteq A$ for which $\alpha$ has no neighbour in $B$ in
    $\Gamma$, the random variable $Y_\alpha$ is independent of the
    family $\{Y_\beta : \beta \in B\}$.
    Then, for every $t \geq 0$,
    $$
        \mathbb{P}\left(X \leq \mathbb{E}X - t\right)
        \leq
        \exp\left(
            -\frac{2t^2}{(\Delta(\Gamma)+1)|A|}
        \right).
    $$
\end{theorem}
\end{document}